\documentclass[11pt,letterpaper]{article}
\usepackage[letterpaper,margin=1.02in,top=1in,bottom=1.02in,headheight=14pt,headsep=17pt,footskip=30pt]{geometry}
\usepackage{amsmath,amssymb,amsthm,booktabs,enumitem,microtype}
\usepackage{fancyhdr,xcolor}
\usepackage{hyperref}
\definecolor{graphite}{HTML}{384754}
\definecolor{linkink}{HTML}{18465B}
\hypersetup{colorlinks=true,linkcolor=linkink,citecolor=linkink,urlcolor=linkink,
  pdftitle={Trading Prophets under Downward-Closed Constraints},
  pdfauthor={Matthew Schaller},pdfsubject={Combinatorial optimization, December 2026},
  pdfkeywords={trading prophets, fractional covering, exchangeability, random order}}
\newtheorem{theorem}{Theorem}[section]
\newtheorem{lemma}[theorem]{Lemma}
\newtheorem{proposition}[theorem]{Proposition}
\newtheorem{corollary}[theorem]{Corollary}
\theoremstyle{definition}

\theoremstyle{remark}

\newcommand{\E}{\mathbb{E}}
\setlist{topsep=4pt,itemsep=3pt,parsep=0pt,leftmargin=1.65em}
\setlist[itemize,1]{label=$\bullet$}
\newcommand{\F}{\mathcal{F}}
\newcommand{\G}{\mathcal{G}}
\newcommand{\one}{\mathbf{1}}
\begin{document}
\thispagestyle{plain}
\begin{center}
{\LARGE\bfseries Trading Prophets under\\[3pt]
Downward-Closed Constraints\par}
\vspace{12pt}
{\large Matthew Schaller\par}
\vspace{5pt}
{\small\color{graphite} December 22, 2026\par}
\end{center}
\begin{abstract}
An online trader chooses a feasible portfolio after seeing each price vector. A prophet knows the entire price path. For a downward-closed family with fractional covering number $D$, the sharp ratio of expected profits under a known i.i.d.\ law is $1/(1+D)$. With no law or sample, the sharp randomized ratio over $n$ dates is $(n-2)/((n-1)(1+D))$. Comparing successive observations attains it for all exchangeable prices. One extra i.i.d.\ sample restores the known-law ratio. For bipartite matchings of maximum degree $\Delta$, $D=\Delta$ and the deterministic ratio without a law or sample is $\lfloor(n-2)/(\Delta+1)\rfloor/(n-1)$. We also allow different constraints for the players, analyze one-sample trading for independent draws in random order and quantify the benefit of observing the previous price.
\end{abstract}

\section{Introduction}
Suppose each stock has one sector and one principal customer. A portfolio may contain at most one stock per sector and one per customer. The stocks are edges of a bipartite graph, and the portfolios are matchings. Taking the edge of largest expected gain can rule out two compatible edges worth more together. How much expected profit can a trader guarantee against a prophet who sees the entire price path?

Correa et al.~\cite{single} introduced the single-stock problem. Rajput, Chiplunkar and Vaish~\cite{rcv} obtained the sharp ratio for matroids. In Section~6 of their expanded paper they ask about other constraints, specifically bipartite matching. We answer this question using fractional covers.

Let $\F$ be a family of portfolios closed under taking subsets and containing all singletons. Its fractional covering number $D$ is the minimum total nonnegative weight on feasible portfolios that covers each stock to weight at least one.

\begin{theorem}\label{main}
For $n\ge2$ dates and a common family $\F$, the optimal randomized ratios are
\[
\begin{array}{@{}lc@{}}
\text{Known i.i.d.\ law, or unknown i.i.d.\ law with one extra sample}
   &\displaystyle\frac{1}{1+D}\\[12pt]
\text{Unknown i.i.d.\ law without a sample}
   &\displaystyle\frac{n-2}{(n-1)(1+D)}\\[12pt]
\text{Arbitrary exchangeable law, known or unknown}
   &\displaystyle\frac{n-2}{(n-1)(1+D)} .
\end{array}
\]
For bipartite matchings of maximum degree $\Delta$, $D=\Delta$ and the first ratio is $1/(1+\Delta)$.
\end{theorem}
\noindent For one stock, $D=1$. Correa et al.~\cite[Theorem~5]{single} proved the lower bound $(n-2)/(2(n-1))$ for unknown i.i.d.\ prices, also allowing a common random shift. We prove sharpness, allow arbitrary portfolio families as above and extend the result to all exchangeable sequences.

The comparison rule costs just the first interval. A hidden translation explains why. In the last two models a current-price rule guarantees zero (Corollary~\ref{nohistory}). Section~\ref{det} gives the cost of removing private randomness. Sections~\ref{random} and~\ref{three} treat independent prices in random order.

\section{The value of a known distribution}\label{known}
There are $m\ge1$ stocks and $n\ge2$ dates. Each price vector $P_t$ is integrable. Both families are known. The trader observes $P_t$ before choosing $S_t\in\F$ to hold until date $t+1$, one share per stock. The prophet chooses from $\G$ with full foresight. Both families are downward closed on $[m]=\{1,\ldots,m\}$ and contain every singleton. Both start empty, may switch freely without fees or a budget constraint, and liquidate on date $n$. Writing $v(S)=\sum_{i\in S}v_i$, profit is
\[
                \sum_{t=1}^{n-1}(P_{t+1}-P_t)(S_t).
\]
An online rule is measurable and may use the past and, unless excluded, private randomness. The optimal ratio is the supremum over allowed rules of the infimum of expected profit divided by expected prophet profit, over instances with positive denominator. For known laws the rule may use the law. For unknown laws one rule must work for the entire class. Stocks on the same date may be arbitrarily dependent. We allow atoms unless stated otherwise.

Other variants change the trading rules. Azar et al.~\cite{azar} study initial inventory and transaction costs. Aggarwal et al.~\cite{asym} allow distinct buying and selling prices with a capacity constraint.

Put $h_\F(v)=\max_{S\in\F}v(S)$ and similarly for $\G$. These functions are subadditive and positively homogeneous. Downward closure gives $h_\F(v)=h_\F(v^+)$, where $v^+,v^-$ are the nonnegative parts with $v=v^+-v^-$. Define
\begin{equation}\label{cost}
 C=\max_{\substack{y\ge0\\h_\F(y)\le1}}
       \left(\sum_i y_i+h_\G(y)\right).
\end{equation}
Write $\one$ for the all-ones vector and $\one_T$ for the incidence vector of $T$. The feasible region in~\eqref{cost} lies in $[0,1]^m$ since singletons are feasible. For $a\ge0$, linear programming duality gives
\begin{equation}\label{dual}
 \tau_\F(a)=\min_{\lambda\ge0}\left\{\sum_{S\in\F}\lambda_S\ \middle|\
       \sum_{S\ni i}\lambda_S\ge a_i\ \forall i\right\}
 =\max_{\substack{y\ge0\\h_\F(y)\le1}}a\cdot y .
\end{equation}
Thus $C=\max_{T\in\G}\tau_\F(\one+\one_T)$. For $\G=\F$, any dual maximizer for $D=\tau_\F(\one)$ satisfies $h_\F(y)=1$ by scaling, so $C=1+D$.

\begin{theorem}\label{iid}
For known i.i.d.\ prices the optimal ratio is $1/C$.
\end{theorem}
\begin{proof}
Let $X,X'$ be independent copies of the price vector centered at its mean. By the one-period reduction in~\cite{rcv}, expected profits per interval are $A=\E h_\F(-X)$ and $B=\E h_\G(X'-X)$. Indeed, the trader maximizes the sum of known means minus current prices and the prophet maximizes the realized gain. Each choice leaves all future holdings available. Hence
\[
 B\le \E h_\G(-X)+\E h_\G(X')\le
 \E\left[h_\G(X^-)+\sum_i X_i^-\right]\le CA,
\]
using $\E X_i^+=\E X_i^-$ and~\eqref{cost}.

For sharpness, weight the rare moves of~\cite{rcv} by an optimizer $y$ in~\eqref{cost}. Then $h_\F(y)=1$. Let $X$ take $-y$ and each $y_i e_i$ for $y_i>0$, with probability $\varepsilon$ apiece, and zero with the remaining probability $r$. Here $e_i$ is a unit vector. The law is centered and $A=\varepsilon$ since $h_\F(y)=1$. Moves from $-y$ to zero and from zero to each $y_i e_i$ give $B\ge\varepsilon r C$. Let $\varepsilon\downarrow0$. Adding $2$ to each coordinate makes all prices positive.
\end{proof}
\section{Applications of the covering formula}\label{constraints}
Let $K_\F$ be the convex hull of the incidence vectors of feasible sets. For $a\ge0$ and $t>0$,
\begin{equation}\label{hull}
             \tau_\F(a)\le t\quad\Longleftrightarrow\quad a/t\in K_\F .
\end{equation}
Indeed, pad the cover with weight on the empty set and divide by $t$. Sample from this distribution and delete stocks independently as needed to reduce their inclusion probabilities to $a_i/t$. Conversely, multiplying a convex combination by $t$ gives a cover.

A matroid is a downward-closed family satisfying exchange. If $S,T$ are feasible with $|S|<|T|$, then some member of $T\setminus S$ can be added to $S$. For any family $\mathcal H$, put $r_{\mathcal H}(A)=\max_{T\in\mathcal H}|A\cap T|$.

\begin{corollary}\label{intersection}
If $\F$ is the intersection of two matroids with ranks $r_1,r_2$, then
\[
 C=\max_{j=1,2}\max_{\varnothing\ne A\subseteq[m]}
       \frac{|A|+r_\G(A)}{r_j(A)},\qquad
 D=\max_{j=1,2}\max_{\varnothing\ne A\subseteq[m]}\frac{|A|}{r_j(A)}.
\]
\end{corollary}
\begin{proof}
We apply the known fractional colouring identity~\cite[Theorems 8.1 and 8.3]{color}. By Edmonds' intersection theorem~\cite{edmonds}, here $K_\F$ is given by $x\ge0$ and $x(A)\le r_j(A)$ for both ranks. Apply~\eqref{hull} to $\one+\one_T$ and maximize over $T\in\G$. The second formula follows by taking demands $\one$.
\end{proof}

For bipartite matchings the two vertex classes give two partition matroids. A vertex of maximum degree $\Delta$ requires cover weight at least $\Delta$, and K\H{o}nig's edge colouring theorem~\cite{konig} gives $\Delta$ matchings covering all edges. More generally, with capacity $b_v\ge1$ at each vertex $v$, $D=\max\{1,\max_v \deg(v)/b_v\}$ for integer capacities. Within each partition the rank adds over blocks, so the largest ratio is attained within one block.

\begin{proposition}\label{density}
The density $d=\max_{A\ne\varnothing}|A|/r_\F(A)$ satisfies $d\le D$. Equality holds for intersections of two matroids. Four stocks are necessary and sufficient for a strict inequality.
\end{proposition}
\begin{proof}
The vector $\one_A/r_\F(A)$ is dual feasible in~\eqref{dual}. For the intersection use $r_\F(A)\le r_j(A)$ and Corollary~\ref{intersection}. The following examples list maximal sets, with $BC$ denoting $\{B,C\}$. Primal weights follow the listed sets and dual weights follow $A,B,C,D$. Equal objectives certify the claimed $D$.
\begin{center}\small
\begin{tabular}{@{}lccccr@{}}\toprule
Maximal sets & $d$ & Cover weights & Dual weights & $D$ & $1/(1+D)$\\\midrule
$A,BC,BD,CD$ & $2$ & $(1,1/2,1/2,1/2)$ & $(1,1/2,1/2,1/2)$ & $5/2$ & $2/7$\\
$AB,AC,AD,BCD$ & $3/2$ & $(1,1,1,2)/3$ & $(2,1,1,1)/3$ & $5/3$ & $3/8$\\\bottomrule
\end{tabular}
\end{center}
In the first row a missing pair and the full set have density two. In the second every pair is feasible and a triple containing $A$ has rank two. Checking the remaining subset sizes gives the displayed values.

If the full set is feasible, both parameters equal one. If no pair is feasible, both equal $m$. On three stocks with a feasible pair and a missing pair, the former plus the remaining singleton give $D\le2$, and the latter gives $d\ge2$. If all three pairs but no triple are feasible, give each pair weight $1/2$ to obtain $D=d=3/2$.
\end{proof}

The gap can be unbounded. Take the minimal infeasible sets as the edges of a hypergraph. Its independent sets are precisely $\F$, so $d$ is its Hall ratio and $D$ its fractional chromatic number. By Bitonti et al.~\cite{bitonti}, forbidding only triples can give $d=3/2$ with $D$ arbitrarily large. For any $\delta>0$, Davies et al.~\cite[Theorem~1]{davies} obtain $d\le2+\delta$ and arbitrarily large $D$ by forbidding only pairs. In either case the sharp trading ratio for the common family can be arbitrarily small.

\section{Trading with two observations}\label{free}
A price sequence is \emph{exchangeable} if its joint law is unchanged by any permutation of the dates. Examples include a fixed list in uniformly random order, independent draws from different laws presented in random order, and an i.i.d.\ sequence shifted by a common random vector independent of the draws.

For each $d\in\mathbb R^m$, choose $s(d)$ to be the incidence vector of a set in $\G$ maximizing $d(S)$, breaking ties deterministically in a fixed order. Define
\[
        u(d)=s(d)-s(-d),\qquad N(d)=h_\G(d)+h_\G(-d).
\]
Then $u$ is odd, $u(d)\cdot d=N(d)$ and $|u(d)\cdot v|\le N(v)$ for every $v$. The function $N$ is a norm since $\G$ allows singletons.

\begin{lemma}\label{comparison}
Let $X,Y,Z$ be three consecutive exchangeable price vectors. After observing $X,Y$, choose a random portfolio in $\F$ with inclusion probabilities
\begin{equation}\label{policy}
                  p(X-Y)=\frac{\one+u(X-Y)}{C}.
\end{equation}
The expected profit on the move from $Y$ to $Z$ is exactly $B/C$, where $B=\E h_\G(Z-Y)$ is the prophet's expected profit on that interval.
\end{lemma}
\begin{proof}
For $d=X-Y$, we have $0\le p(d)\le(\one+s(d))/C$ coordinatewise. The larger vector belongs to $K_\F$ by~\eqref{hull} and the definition of $C$. Thinning gives a distribution with the desired marginals. Only finitely many pairs of sets can occur, so a distribution can be fixed in advance for each pair.

Draw the portfolio using fresh independent randomness. The constant part of~\eqref{policy} contributes zero in expectation. Interchanging $X$ and $Y$ changes the sign of $u(X-Y)$ while leaving the joint law unchanged. Thus
\begin{align*}
 C\,\E[p(X-Y)\cdot(Z-Y)]
    &= \E[u(X-Y)\cdot(Z-Y)]\\
    &= \tfrac12\E[u(X-Y)\cdot((Z-Y)-(Z-X))]\\
    &= \tfrac12\E N(X-Y)=B .
\end{align*}
The last equality uses exchangeability once more.
\end{proof}

\paragraph{An explicit matching rule.}
For $\F=\G$ choose a random feasible set $R$ with marginals $\one/D$ by~\eqref{hull}. Independently, with probability $1/(1+D)$ take the set with incidence vector $s(d)$. Otherwise take $R$ and delete the members of the set with incidence vector $s(-d)$. Stock $i$ then has probability $[s_i(d)+1-s_i(-d)]/(1+D)$, as in~\eqref{policy}. For bipartite matchings, fix a proper $\Delta$-edge colouring and take $R$ to be a uniformly chosen colour class. Each comparison thus needs just two maximum-weight matchings and a random choice among $\Delta+1$ options.

\begin{theorem}\label{unknown}
For families $\F,\G$, the optimal ratio in each of the following models is
\begin{equation}\label{exact}
                     \frac{n-2}{(n-1)C}.
\end{equation}
\begin{enumerate}[label=\textup{(\roman*)}]
\item The prices are i.i.d.\ from an unknown law, with no prior sample.
\item The prices are exchangeable, even if the trader knows the joint law.
\end{enumerate}
\end{theorem}
\begin{proof}
Stay empty on the first interval and use~\eqref{policy} thereafter. By Lemma~\ref{comparison} the expected profit is $(n-2)B/C$ against $(n-1)B$, also valid for $n=2$.

To prove sharpness take the rare-move law in Theorem~\ref{iid} and draw i.i.d.\ copies $X_1,\ldots,X_n$. Independently choose $J_i$ uniformly from $\{1,\ldots,L\}$ for each stock, $L>2$. Set $W_i=2+y_iJ_i$ and $P_t=W+X_t$. These prices are positive and exchangeable. The prophet still earns $(n-1)B$ in expectation. Give the trader the law, leaving the realized $W$ hidden.

For each coordinate with $y_i>0$, write $P_{1,i}=2+y_i j_i$. Call the observation interior when every such $j_i$ lies between $2$ and $L-1$ inclusive. Conditional on any possible $X_1$, each interior observation has the same probability $L^{-s}$, where $s$ counts the positive $y_i$. Indeed, the shock changes each grid index by at most one, and coordinates with $y_i=0$ stay fixed. Thus the interior gives no information on $X_1$, so
\[
 \E[P_2-P_1\mid P_1]=\E[X_2-X_1\mid P_1]=0
\]
there. Outside the interior, an event of probability $1-(1-2/L)^s\le1-(1-2/L)^m$, the first gain is at most $2m$. From date two onward, even revealing $W$ would give at most $A=\E h_\F(-X_1)$ in expectation per interval by independence. Thus the full-history ratio is bounded by
\[
 \frac{2m[1-(1-2/L)^m]+(n-2)A}{(n-1)B}.
\]
First let $L\to\infty$ for fixed $\varepsilon$, then let $\varepsilon\downarrow0$ so that $A/B\to1/C$.

An unknown-law rule guaranteeing a larger ratio for every fixed translate $w+X_t$ would preserve that guarantee after averaging over $W$, contradicting the same bound.
\end{proof}

Call a rule \emph{current-price} if its portfolio depends only on the date, the current vector, independent randomness and the law when supplied. It cannot use earlier information, even through past holdings.

\begin{corollary}\label{nohistory}
In both models of Theorem~\ref{unknown}, the optimal current-price ratio is zero.
\end{corollary}
\begin{proof}
For the shifted law above, each pair $(P_t,P_{t+1})$ has the first pair's distribution. The first-interval bound thus applies on every date, even for a different rule on each date. The ratio is at most $2m[1-(1-2/L)^m]/B$, which tends to zero for fixed $\varepsilon$. Averaging over $W$ gives the unknown i.i.d.\ case as before. Staying empty attains zero.
\end{proof}

\begin{corollary}\label{onesample}
With one extra independent sample from an unknown i.i.d.\ law, the optimal ratio is $1/C$.
\end{corollary}
\begin{proof}
Use the sample as the observation preceding $P_1$ in~\eqref{policy}. Lemma~\ref{comparison} now applies on every interval. With the law known, the sample could be simulated, so Theorem~\ref{iid} gives the upper bound.
\end{proof}

This proves Theorem~\ref{main}. The ratio~\eqref{exact} also holds for an unknown fixed list in uniformly random order. It follows by exchangeability, and any improvement would carry over to the unknown i.i.d.\ model by averaging over lists of independent draws. Constant lists give zero profit.

For one stock, hold after a fall, stay empty after a rise and toss a fair coin after a tie. Correa et al.~\cite[Lemmas~7 and~8]{single} obtained the scalar one-sample guarantee by selecting uniformly from earlier observations, including the sample. Here the immediately preceding observation suffices.

\newpage
\subsection{What changes without private randomness?}\label{det}
For matchings, cycle through the $\Delta+1$ actions of Section~\ref{free}. Identically distributed triples give expected gain $B$ per block. An incomplete block cannot improve the guarantee.

\begin{theorem}\label{detthm}
For $\F=\G$ and unknown i.i.d.\ prices let $T=n-2$ without a sample and $T=n-1$ with one independent sample. The optimal deterministic ratio is at most
\[
 \frac{\alpha_T}{n-1},\qquad \alpha_T=\max_{q\in\{0,\ldots,T\}}\min\{q,T-qD\}.
\]
Equality holds for matroids and bipartite matchings with integer vertex capacities. The same holds for unknown exchangeable laws without a sample. For ordinary bipartite matchings $\alpha_T=\lfloor T/(\Delta+1)\rfloor$.
\end{theorem}

\begin{proof}
\emph{Upper bound.} Fix a deterministic rule. Take an optimal dual $y$ for $D$, so that $y\ge0$, $h_\F(y)=1$ and $\sum_i y_i=D$. Let $I$ be its support and $s=|I|$.

We first choose a price vector $x$ and positive integers $r_0$ and $r_i$ for $i\in I$. With a sample put $x=2\cdot\one$ and let all these integers be one. Without a sample the first portfolio is a function $\sigma$ of the first price vector alone, and we want
\begin{equation}\label{same}
 \sigma(x+r_iy_ie_i)=\sigma(x)\quad(i\in I),\qquad \sigma(x-r_0y)=\sigma(x).
\end{equation}
For $j\in\{1,\ldots,N\}^I$ let $x(j)$ have coordinates $1+j_iy_i$ for $i\in I$ and $1$ elsewhere. Colour $j$ by $\sigma(x(j))$. On a line of the grid traversed in a fixed direction, at most $|\F|$ points have no later point of the same colour, namely the last point of each colour. Apply this to the $sN^{s-1}$ lines parallel to an axis, traversed upwards, and to the lines in direction $-\one$. Each of the latter starts at a point with some coordinate equal to $N$, so there are at most $sN^{s-1}$ of them. If $N>2s|\F|$, fewer than $N^s$ points lack a successor on some line through them. Any other point gives~\eqref{same}, and all prices involved are at least one.

Now fix one of the $s+1$ vectors $v=r_iy_ie_i$ or $v=-r_0y$. Let each price, and the sample if there is one, equal $x+v$ with probability $\varepsilon$ and $x$ otherwise, independently. Put $\ell=r_iy_i$ or $\ell=r_0$ respectively. Then $|v(S)|\le\ell$ for every $S\in\F$, since $h_\F(y)=1$. The prophet gains $\ell$ on each move from $x$ to $x+r_iy_ie_i$, or from $x-r_0y$ to $x$, and nothing otherwise. The expected profit of the prophet is $(n-1)\varepsilon(1-\varepsilon)\ell$.

Let $S_t$ be the portfolio held on interval $t$ when every observation so far equals $x$, the sample included. Let $w_i$ be the number of intervals $t$ among the last $T$ with $i\in S_t$. Without a sample the first interval earns zero in expectation. Indeed, by~\eqref{same} the rule holds $S_1$ whatever the first price, and the first two prices are i.i.d. On each of the last $T$ intervals the price changes in one of three ways.
\begin{enumerate}[label=\textup{(\alph*)}]
\item Every observation so far equals $x$ and the next price is $x+v$. The rule holds $S_t$ and gains $v(S_t)$. The probability is $\varepsilon(1-O(\varepsilon))$.
\item The current price is the first observation equal to $x+v$ and the next price is $x$. The probability is at most $\varepsilon$ and the gain is at most $h_\F(-v)$, which is $0$ for $v=r_iy_ie_i$ and $\ell$ for $v=-r_0y$.
\item An earlier observation equals $x+v$ and the price changes on this interval. The probability is $O(\varepsilon^2)$ and the gain is at most $\ell$ in absolute value.
\end{enumerate}
Summing over the last $T$ intervals, the trader's expected profit is at most
\[
 \varepsilon\ell\,w_i+O(\varepsilon^2\ell)\quad\text{for }v=r_iy_ie_i,\qquad
 \varepsilon\ell\,(T-y\cdot w)+O(\varepsilon^2\ell)\quad\text{for }v=-r_0y .
\]
Divide by the prophet's profit and let $\varepsilon\downarrow0$. With $q=\min_{i\in I}w_i$, the rule guarantees at most
\[
 \frac{1}{n-1}\min\Big\{\min_{i\in I}w_i,\ T-y\cdot w\Big\}\le\frac{\min\{q,T-qD\}}{n-1}\le\frac{\alpha_T}{n-1},
\]
since $y\cdot w\ge q\sum_iy_i=qD$ and $q\in\{0,\ldots,T\}$. These laws are i.i.d., hence exchangeable, so the bound also holds for unknown exchangeable laws.

\emph{Lower bound.} In either claimed equality case, choose $q$ attaining $\alpha=\alpha_T$ and put $K=K_\F$. If $\alpha=0$ stay empty. Otherwise use the following facts.
\begin{enumerate}[label=\textup{(\roman*)}]
\item Every integer vector in $TK$ is a sum of $T$ incidence vectors of feasible sets.
\item The polytope $TK\cap(2q\one-TK)$ has integer vertices.
\end{enumerate}
For a matroid, $K$ is the polymatroid of the rank function. For a bipartite graph it is defined by the bounds $0\le x\le\one$ and the capacity constraints, a totally unimodular system. By Gijswijt and Regts~\cite[Theorems~6 and~10]{icp} both belong to the class defined in~\cite[(3)]{icp}. Its definition contains (ii), and (i) is~\cite[Lemma~2]{icp}.

Let $\mathcal Z=\{z:q\one+z\in TK,\ q\one-z\in TK\}$. This is the polytope in (ii) translated by $-q\one$. Its vertices are integer and $\mathcal Z=-\mathcal Z$. For $v,w\in K$,
\[
 0\le q\one+\alpha(v-w)\le q\one+\alpha v\in (qD+\alpha)K\subseteq TK,
\]
since $\alpha\le q$, $w\le\one$, $\one/D\in K$ and $qD+\alpha\le T$. Downward closure and the same argument with $v,w$ interchanged give $\alpha(K-K)\subseteq\mathcal Z$. Since $\alpha u(d)\in\mathcal Z$,
\begin{equation}\label{support}
 \max_{z\in\mathcal Z}z\cdot d\ \ge\ \alpha\,u(d)\cdot d=\alpha N(d).
\end{equation}
Choose an integer maximizer $z(d)$ in~\eqref{support} lexicographically for $d$ with first nonzero entry positive. Set $z(-d)=-z(d)$ and $z(0)=0$. By (i) decompose $q\one+z(d)$ into incidence vectors of $S_1(d),\ldots,S_T(d)\in\F$, once for each possible value of $z(d)$.

Without a sample, stay empty on the first interval. On the $j$th of the last $T$ intervals hold $S_j(X-Y)$ for current price $Y$ and previous observation $X$ (the sample on date one). All $T$ triples including the next price $Z$ have the same law by exchangeability. Total expected profit is
\[
 \E[(q\one+z(X-Y))\cdot(Z-Y)]=\tfrac12\E[z(X-Y)\cdot(X-Y)]\ge\tfrac\alpha2\E N(X-Y)=\alpha B .
\]
Here the constant term vanishes, the equality is the swap in Lemma~\ref{comparison} and the inequality is~\eqref{support}. Dividing by $(n-1)B$ gives the ratio $\alpha/(n-1)$. For ordinary bipartite matchings $D=\Delta$, and $\min\{q,T-q\Delta\}$ is largest at $q=\lfloor T/(\Delta+1)\rfloor$, where it equals $q$.
\end{proof}

For $K_5$ allow subsets of stars. Half weight per star and $y_i=1/4$ certify $D=5/2$. Any three stars miss an edge, so for $T=3$ a perturbation there forces ratio zero. Allowing up to two of five stocks gives the same $D$ but attains $\alpha_3=1/2$.

\paragraph{Ties for one stock.}
With no sample and an unknown atomless i.i.d.\ law, stay empty first and then hold exactly after a fall. Ties have probability zero, so this implements~\eqref{policy} deterministically and guarantees $(n-2)/(2(n-1))$. For three dates this gives $1/4$, whereas allowing atoms gives deterministic ratio zero.

For sharpness, add independent uniform $[0,\delta]$ noise to each price in Theorem~\ref{unknown}. Each fixed translate becomes atomless. A randomized rule on the original prices can simulate the noisy inputs. For any holdings the profit changes by at most $(n-1)\delta$, hence so does the prophet's optimum. Average over $W$ and let $\delta\downarrow0$ with $\varepsilon,L$ fixed. The benchmark stays positive and the upper bound there holds uniformly over simulated rules. The same limits in $L,\varepsilon$ now give sharpness.

\newpage
\section{Independent draws in random order}\label{random}
Draw independently from $n$ possibly different laws and present these $n$ vectors in uniformly random order. Source labels are hidden. A sample is an independent draw from the uniform mixture of the laws. It removes no source from the sequence.

\begin{theorem}\label{mixture}
With one mixture sample the trader can guarantee
\begin{equation}\label{quadratic}
                  \frac1C\left(1-\frac{1}{n(n-1)}\right).
\end{equation}
The same guarantee holds for known laws.
\end{theorem}
\begin{proof}
Use~\eqref{policy} with the sample as the previous observation on date one, then use successive prices. Write $X,Y$ for the first two prices and $B=\E h_\G(Y-X)$. Every later interval contributes $B/C$ by Lemma~\ref{comparison}. We prove that the first contributes at least $(1-1/n)B/C$.

Let $R$ be the sample and $J,I$ the independent uniform source labels of $R,X$. Denote source means by $\mu_i$ and their average by $\bar\mu$. Write $b_i=\E h_\G(L_i-L_i')$ for independent draws from source $i$. Then
\[
 B_0=\E h_\G(R-X)=\frac{n-1}{n}B+\frac1{n^2}\sum_i b_i .
\]
Conditional on $I,R,X$, the mean of $Y$ is $\bar\mu+(\bar\mu-\mu_I)/(n-1)$. Write $U=u(R-X)$. Swapping the i.i.d.\ pairs $(J,R),(I,X)$ reverses the sign of $U$. Thus
\[
 \E[U\cdot(\bar\mu-X)]=\tfrac12\E[U\cdot(R-X)]=B_0,\qquad
 \E[U\cdot(\bar\mu-\mu_I)]=\tfrac12\E[U\cdot(\mu_J-\mu_I)].
\]
Since $\E(Y-X)=0$, the expected first profit $A_1$ satisfies
\begin{equation}\label{first}
 C A_1=B_0+\frac{1}{2(n-1)}
                  \E[u(R-X)\cdot(\mu_J-\mu_I)] .
\end{equation}

Fix $I=i$ and $J=j$ distinct. Let $V=R-X$ under this conditioning, $a=\E V$ and $V'$ an independent copy. Set $H=\E[u(V)\cdot a]=\E[u(V)\cdot V']$. The norm bound gives
\[
 u(V)\cdot V'+u(V')\cdot V\ge u(V)\cdot V'-N(V)
       =u(V)\cdot(V'-V)\ge-N(V'-V).
\]
Taking expectations gives $2H\ge-\E N(V'-V)\ge-2(b_i+b_j)$ by the triangle inequality and $\E N(L_i-L_i')=2b_i$. Equal labels contribute zero to the correction in~\eqref{first}. Summing over distinct ordered labels bounds that correction below by $-\sum_i b_i/n^2$. This cancels the same-source term in $B_0$, as required.

Adding the remaining $n-2$ intervals and dividing by $(n-1)B$ proves~\eqref{quadratic}. A trader who knows the laws can generate the sample independently.
\end{proof}

For matroids of density $d$, Rajput et al.~\cite[Theorem~1.6]{rcv} obtain $1/(1+d)-2/n$. For one stock, a fixed threshold gives $1/2-O(1/n)$ by Correa et al.~\cite[Theorem~4]{single}. Correa et al.~\cite[Section~1.2]{sep} obtain a uniform $1/6$ and the sharp two-date value $1/3$ with thresholds. These comparisons use known laws. Our two-observation rule needs only a mixture sample and falls short of $1/C$ by a relative error of at most $1/(n(n-1))$.

\newpage
\subsection{Sharpness on the first interval}\label{firstonly}
The first decision has a separate minimax value. Here the trader knows $n$ and receives one independent mixture sample, without being told the source laws.

\begin{proposition}\label{sampleopt}
For one stock the optimal first-interval ratio is $(n-1)/(2n)$. Thus for two dates the optimal total ratio is $1/4$. For every $n$, bound~\eqref{quadratic} is sharp for the specific comparison rule in Theorem~\ref{mixture}.
\end{proposition}
\begin{proof}
The proof of Theorem~\ref{mixture} gives the lower bound. Fix $0<\varepsilon<1$. Let $n-1$ sources give zero and let the remaining source give $-\varepsilon$ with probability $1-\varepsilon$ and $1/\varepsilon$ otherwise. Write $X,Y$ for the first two prices and $R$ for the sample. The prophet's expected first gain is
\[
 B=\frac{1+\varepsilon(1-\varepsilon)}{n}\longrightarrow\frac1n.
\]
For the comparison rule, conditional on $X=0$ the holding probability is $(n-1)/(2n)+\varepsilon/n$. The event that the first source is constant and the second exceptional has probability $1/n$, and the exceptional mean tends to one. The contribution from $X=-\varepsilon$ is at most $\varepsilon$ in magnitude. For $X=1/\varepsilon$ the rule holds only on a tie, with probability $1/2$ then. This contributes $-\varepsilon/(2n^2)$. Hence $A_1\to(n-1)/(2n^2)$. Later intervals each earn $B/2$, proving sharpness for this rule.

To bound an arbitrary rule, let $p(r,x)\in[0,1]$ be its holding probability. We average ratios over a family of fixed changes of scale, sign and location. Independently choose a fair sign $V$, a uniform $T$ on $[0,L]$ and a uniform $W$ on $[e^{2L},2e^{2L}]$. Replace each price $z$, including the sample, by $W+Ve^Tz$. For fixed parameters this is an admissible instance with positive prices for large $L$. The benchmark is $e^T B$ by exchangeability. Its ratio is therefore the expectation over the original draws of
\[
       p(W+Ve^TR,W+Ve^TX)\,V(Y-X)/B .
\]

Fix $\varepsilon$. For fixed $r,x,v$ the average of the holding probability over $W,T$ differs by $o(1)$ from a number $p_s(L)$ depending only on $s=\operatorname{sgn}(v(r-x))$. Indeed, put $p_s(L)=\E[p(W+se^T,W)]$. Translating $W$ by $ve^Tx$ costs at most $|x|e^{-L}$ in total variation. For $r\ne x$, translating $T$ by $\log|r-x|$ costs at most $|\log|r-x||/L$. These bounds tend to zero uniformly over the finite support. Ties need only the first translation.

Average over $V$. The two tie terms cancel and the average ratio becomes
\[
 \frac{p_+(L)-p_-(L)}{2B}\E[\operatorname{sgn}(R-X)(Y-X)]+o(1)
 = (p_+(L)-p_-(L))\,A_1/B+o(1),
\]
since $\E(Y-X)=0$. The infimum is at most this average, which is bounded by $A_1/B+o(1)$ since $A_1\ge0$ and $p_+(L)-p_-(L)\le1$. Letting $L\to\infty$ and then $\varepsilon\downarrow0$ proves the claim.
\end{proof}

For two dates, knowing both laws gives $1/3$ by the results cited above, whereas one mixture sample gives $1/4$. For $n>2$, Proposition~\ref{sampleopt} does not give an upper bound of~\eqref{quadratic} for arbitrary full-history rules.

\newpage
\section{The value of the previous price}\label{three}
With one stock and three dates, Theorem~\ref{mixture} gives $5/12$. A direct first-date calculation improves the bound when the laws are known. It also quantifies the value of the previous price.

\begin{theorem}\label{memory}
For one stock and three independent draws from known laws in uniformly random order, the optimal ratio among rules using only the current price is $3/8$. A rule using the last two prices guarantees at least $7/16$.
\end{theorem}

\begin{proof}
Subtract the common mixture mean from all three prices. Let $X,Y$ be successive observations, $I$ the source of $X$ and $\mu_i$ the centered source means. Write $q_i(x)=\Pr(I=i\mid X=x)$, $\eta(x)=\sum_i q_i(x)\mu_i$ and $U=X+\eta(X)/2$. Since the next source is uniform among the two other labels, $\E[Y-X\mid X]=-U$. The best current-price rule holds if $U<0$. Because the relevant differences are centered, its expected profit and the prophet's per interval are
\[
                 A_1=\tfrac12\E|U|,\qquad B=\tfrac12\E|Y-X|.
\]

Set $s_i=3\E[q_i(X)^2]\ge1/3$ by Jensen, $\sigma_i=\operatorname{sgn}(\mu_i)$ and $\bar\sigma(x)=\sum_j q_j(x)\sigma_j$. Conditioning first on $I$ for the price term and on $X$ for the correction gives
\begin{equation}\label{mean}
 \E|U|\ge\E[\sigma_I U]
 =\tfrac13\sum_i|\mu_i|+\tfrac12\E[\bar\sigma(X)\eta(X)]
 \ge\tfrac13\sum_i(1/2+s_i)|\mu_i|.
\end{equation}
Indeed, $\mu_i\bar\sigma(X)\ge|\mu_i|(2q_i(X)-1)$. Multiply by $q_i(X)$, sum over $i$ and use $\E q_i(X)=1/3$.

Let $x,y$ be independent draws from the mixture, with expectation $\E_0$. Relative to this product law, the successive pair $(X,Y)$ has density $\tfrac32(1-q(x)\cdot q(y))$. This follows by summing over the six distinct ordered source pairs, since the density of source $i$ relative to the mixture is $3q_i$. Put $a=q_i(x)$ and $b=q_i(y)$. We have
\[
 (1-q(x)\cdot q(y))\min(a,b)
 \ge(a+b-2ab)\min(a,b)\ge ab(1-ab).
\]
For the first step bound the other coordinates' dot product by $(1-a)(1-b)$. For $a\ge b$ the second slack is $b^2(1-a)^2$. The other case follows by symmetry. Consequently
\[
 \E\min(q_i(X),q_i(Y))\ge\tfrac32\E_0[ab(1-ab)]
     =\frac{1-s_i^2}{6}\ge\frac{2(1-s_i)}9 .
\]
Subtracting twice this overlap from $2/3$ and applying~\eqref{mean} gives
\[
 \E|\eta(X)-\eta(Y)|\le\sum_i|\mu_i|\E|q_i(X)-q_i(Y)|\le \frac29\sum_i(1+2s_i)|\mu_i|
                 \le \tfrac43\E|U|.
\]
Apply the triangle inequality to $Y-X$ after adding and subtracting the two posterior corrections. The equal marginals give
\[
 \E|Y-X|\le 2\E|U|+\tfrac12\E|\eta(X)-\eta(Y)|
             \le\tfrac83\E|U|.
\]
Thus $A_1\ge3B/8$ on either interval under the current-price rule. On the second interval Lemma~\ref{comparison} guarantees $B/2$, so the two-observation rule earns at least $(3/8+1/2)/2=7/16$ of the benchmark.

\newpage
For sharpness, use three independent sources, indexed by $v=-1,0,1$. Source zero always gives zero. For $v=\pm1$ let
\begin{equation}\label{example}
 X_v=\begin{cases}
      -v &\text{with probability }p,\\
       0 &\text{with probability }1-p-\varepsilon,\\
       cv/\varepsilon &\text{with probability }\varepsilon,
     \end{cases}
 \qquad 0<\varepsilon<1,\quad 0<p\le1-\varepsilon,\quad c>\max(p,\varepsilon).
\end{equation}
Call the last outcome a spike. A common translation makes all prices positive. Put $r=c-p$. The source means are $rv$. A nonzero price identifies its source $v$ and predicts a next price of $-rv/2$. At zero the conditional mean is zero by symmetry. Taking positive parts and averaging over sources gives
\[
 A_1=\frac{p|1-r/2|+c+\varepsilon r/2}{3},\qquad
 B=\frac{2(c+p)-2p\varepsilon}{3}.
\]
Indeed, the expected absolute distances from zero are both $c+p$. For the other pair, the two absolute prices add except when one is a spike and the other an ordinary nonzero price. This subtracts $2$ with probability $2p\varepsilon$, giving $2(c+p)-4p\varepsilon$. The sum of the three distances is $6B$.

Take $p=1-\varepsilon$ and $c=3-\varepsilon$. Then $r=2$, $A_1=1$ and $B\to8/3$. Thus no current-price rule can guarantee more than $3/8$.
\end{proof}

\begin{proposition}\label{bracket}
For one stock and three dates in the same known-law random-order model, the optimal ratio $\rho$ with full history satisfies
\[
             \frac{7}{16}\le\rho\le\frac{2\sqrt{2}-1}{4}.
\]
\end{proposition}
\begin{proof}
Theorem~\ref{memory} gives the lower bound. For the upper bound let $X,Y,Z$ be the three prices in arrival order. Put $M=\E[Z\mid X,Y]$ and write $[X,Y]$ for the interval with these endpoints in either order. The best expected second gain is $A_2=\E[(M-Y)^+]=\tfrac12\E|M-Y|$. By exchangeability $M$ can be chosen symmetric in $X,Y$. Hence
\[
 2A_2=\tfrac12\E\big[|M-X|+|M-Y|\big]
      = B+\E\operatorname{dist}(M,[X,Y]).
\]
Use~\eqref{example} with $0<p<1$ fixed, $0<\varepsilon<1-p$ and $c=2-\varepsilon$, so $r=2-p-\varepsilon$. If the first two observations are zero, symmetry gives $M=0$. If both are nonzero, they use both nonzero sources, again giving $M=0$. If just one is nonzero and identifies source $v$, the observed zero came from source zero with conditional probability $1/(2-p-\varepsilon)$. Thus $M=-rv/(2-p-\varepsilon)=-v$.

The distance is one precisely when exactly one of $X,Y$ is a spike. Its companion is then either zero or a unit price of the same sign. With no spike or two spikes the interval contains $M$. Thus $2A_2-B=2\varepsilon/3+2\varepsilon(1-\varepsilon)/3\to0$, according as the first pair includes source zero or not. The first gain and benchmark above satisfy $A_1\to(4+p^2)/6$ and $B\to(4+2p)/3$. Taking $p=2\sqrt2-2$ gives
\[
 \rho\le\lim_{\varepsilon\downarrow0}\frac{A_1+A_2}{2B}
       =\frac14+\frac{4+p^2}{8(2+p)}=\frac{2\sqrt2-1}{4}. \qedhere
\]
\end{proof}

Over three dates, full history contains at most two prices at any decision. Thus Proposition~\ref{bracket} also bounds the optimal two-observation ratio. Its exact value remains undetermined here. More generally, how close can an online rule come to the i.i.d.\ upper bound $1/C$ for a fixed number of independent sources in random order?

\newpage
\section*{Supplementary material}
The ancillary programs verify the four-stock certificates, test deterministic portfolio decompositions, check the sample and comparison rules, and enumerate all six orders in the three-source examples for rational parameter choices. The proofs are independent of these checks.

\section*{Acknowledgments}
The author selected the problem, directed the research, and verified all arguments and computations. OpenAI's ChatGPT and Anthropic's Claude assisted with arguments, code, and drafting. The author takes full responsibility for all content.

\end{document}